\documentclass[11pt]{article}
\usepackage[margin=1in]{geometry}
\usepackage[T1]{fontenc}
\usepackage{lmodern}
\usepackage{amsmath,amssymb,amsthm}
\usepackage{microtype}
\usepackage[hidelinks]{hyperref}
\hypersetup{
 pdftitle={Sharp simultaneous and weighted bounds for judicious partitions of graphs},
 pdfauthor={},
 pdfsubject={Extremal graph theory},
 pdfkeywords={judicious partition, maximum cut, weighted inequality}}
\numberwithin{equation}{section}
\newtheorem{theorem}{Theorem}[section]
\newtheorem{lemma}[theorem]{Lemma}
\newtheorem{proposition}[theorem]{Proposition}
\newtheorem{corollary}[theorem]{Corollary}
\theoremstyle{remark}

\newcommand{\ph}{\Phi}

\title{Sharp simultaneous and weighted bounds\\
for judicious partitions of graphs}
\author{Yidong Lin\thanks{Center for Discrete Mathematics, Fuzhou University, Fujian 350108, China. Email: \href{mailto:ydlin_fjut@163.com}{\texttt{ydlin\_fjut@163.com}}.}}
\date{}

\begin{document}
\maketitle

\begin{abstract}
Let $G$ be a simple graph with $m$ edges and let $k\ge2$ be an integer.
Write $h(m)=\sqrt{2m+1/4}-1/2$ and
$f_k(m)=m/k^2+(k-1)h(m)/(2k^2)$.
We prove two sharp partition theorems using a common deletion argument.
First, $G$ has a $k$-partition in which each part spans at most
$f_k(m)$ edges and the total internal edge count is at most
$m/k-(k-1)h(m)/(2k)+\gamma_k$ when
$h(m)>\lfloor(k-1)/2\rfloor$, and is zero otherwise, where
$\gamma_k=((k-2)^2-\mathbf1_{\{k\ {\rm odd}\}})/(8k)$.
The parity-dependent constants are best possible.
Second, $G$ has a $k$-partition, also satisfying the bound $f_k(m)$
on each part, for which
\[
 \binom{k+1}{2}e(V_i)+\frac{k}{2}\sum_{j\ne i}e(V_j)\le m
 \qquad(1\le i\le k).
\]
The coefficient $k/2$ is optimal, resolving Problem~4 of
Bollob\'as and Scott.
The first theorem supplies the small-$k$ cases and an integer
rounding reduction for the second.
Both proofs use an independent set with bounded vertex degrees and a
sufficiently large degree sum, with strict inequality outside the
complete-graph case. The simultaneous theorem closes its last
one-edge excess by a boundary-slack argument and a two-vertex exchange;
the weighted theorem uses a deletion strictly below the integer
threshold, with a separate correction for the complete-graph case.
\end{abstract}



\section{Introduction}\label{sec:intro}

Judicious partition problems ask for a vertex partition that controls
several edge counts at once. For a partition
$\mathcal P=(V_1,\ldots,V_k)$ of a graph $G$, put
$M(\mathcal P)=\max_i e(V_i)$ and
$S(\mathcal P)=\sum_i e(V_i)$, where $e(X)$ denotes the number of
edges induced by $X$. Thus $M$ measures the largest internal edge
count, while $m-S$ is the number of crossing edges, where $m=e(G)$.
A maximum $k$-cut is a partition minimizing $S$.
This paper establishes sharp bounds for $M$ and $S$ simultaneously,
and then uses that result to prove an exact weighted inequality
involving the same two quantities.

All graphs are finite and simple. Empty parts are permitted.
If $|V(G)|\ge k$, they can be filled by splitting other parts, without
increasing $M$ or $S$. For disjoint sets $X,Y$, let $e(X,Y)$ denote
the number of edges between them, and let $d_X(v)$ denote the number
of neighbours of $v$ in $X$. We write $G-X=G[V(G)\setminus X]$.
Internal edge vectors are sorted in nonincreasing order before
lexicographic comparison. The fractional part of a real number $x$
is denoted by $\{x\}=x-\lfloor x\rfloor$.

For real $x$, put $T_x=x(x+1)/2$, and, for $m\ge0$, put
$h(m)=\sqrt{2m+1/4}-1/2$. In particular, $T_{h(m)}=m$.
We use the functions
\begin{equation}
 f_k(m)=T_{h(m)/k}
       =\frac{m}{k^2}+\frac{k-1}{2k^2}h(m),
 \qquad
 g_k(m)=\frac{m}{k}-\frac{k-1}{2k}h(m).
 \label{eq:fg}
\end{equation}
Bollob\'as and Scott \cite[Theorem~3]{BS99} proved that every graph
has a $k$-partition satisfying $M\le f_k(m)$.
For $k=2$, their joint theorem \cite[Theorem~1]{BS99} achieves
this bound together with Edwards' large-cut bound \cite{Edwards73}.
Their subsequent Problem~1 \cite{BS02} asked for a corresponding
simultaneous result for general $k$. The sharp form studied in later
work \cite{LX16} asks for
$M\le f_k(m)$ and $S\le g_k(m)+(k-2)^2/(8k)$, combining the
bottleneck bound with the large-cut bound of \cite{BScut02}.

Xu and Yu \cite[Theorem~1.4]{XY11} obtained
$M\le f_k(m)$ together with $S\le g_k(m)+17k/8$.
Liu and Xu \cite{LX16} reduced the additive term to
$(k-2)^2/(2(k-1))$.
Complementary approximations, preserving the large-cut bound while
allowing a small additive loss in the bottleneck bound, were developed
by Fan, Hou and Zeng \cite{FHZ14} and Liu and Xu \cite{LXnote16}.
Kuang and Wang \cite[Theorems~1.3 and~1.6]{KW25} proved the exact
three-partition result, with an improved constant, and established
the original simultaneous bound for every $k\ge3$ when $m<2k^2$.
Our first theorem treats all $k$ and $m$, including the parity
correction suggested by balanced partitions of complete graphs.

Define
\[
 \epsilon_k=\mathbf1_{\{k\text{ odd}\}},\qquad
 \gamma_k=\frac{(k-2)^2-\epsilon_k}{8k},\qquad
 \beta_k=\frac{(k-2)^2}{8k},
\]
and
\begin{equation}
 b_k(m)=
 \begin{cases}
 0,&h(m)\le\lfloor(k-1)/2\rfloor,\\[2pt]
 g_k(m)+\gamma_k,&h(m)>\lfloor(k-1)/2\rfloor.
 \end{cases}
 \label{eq:target-function}
\end{equation}
The zero branch is necessary for odd $k$ at small $m$.

\begin{theorem}[Sharp simultaneous bounds]\label{thm:simultaneous}
For every integer $k\ge2$, every graph with $m$ edges has a
$k$-partition $\mathcal P$ satisfying
\begin{equation}
 M(\mathcal P)\le f_k(m),\qquad S(\mathcal P)\le b_k(m).
 \label{eq:simultaneous}
\end{equation}
\end{theorem}

For even $k$, the same partition has at least
\begin{equation}
 \frac{k-1}{k}m+\frac{k-1}{2k}h(m)-\frac{(k-2)^2}{8k}
 \label{eq:even-cut}
\end{equation}
crossing edges. For odd $k$, the constant in the active range
$h(m)>\lfloor(k-1)/2\rfloor$ is
$(k-1)(k-3)/(8k)$, improving the constant in
\eqref{eq:even-cut} by $1/(8k)$. In the zero range all edges are
crossing. The bottleneck bound and both parity constants are
individually best possible, as shown in Section~\ref{sec:sharpness}.

The second problem gives a more direct relation between the internal
edge counts. For $k\ge3$, Bollob\'as and Scott
\cite[Problem~4]{BS02} asked for the largest real number $c(k)$
such that every graph with $m$ edges admits a $k$-partition satisfying
\begin{equation}
 \binom{k+1}{2}e(V_i)+c(k)\sum_{j\ne i}e(V_j)\le m
 \qquad(1\le i\le k).
 \label{eq:problem}
\end{equation}
They observed that $c(k)\le k/2$ and asked whether equality holds.
Xu and Yu \cite[Corollary~1.6]{XY11} proved the inequality with
$c(k)=k/2$ and an additive error $17k^2/16$ on the right.
Kuang and Wang \cite[Corollary~1.8]{KW25} proved $c(3)=3/2$.
We remove the additive error for every $k$, while retaining the
sharp bottleneck bound.

\begin{theorem}[Sharp weighted inequality]\label{thm:weighted}
For every integer $k\ge2$, every graph with $m$ edges has a
$k$-partition $\mathcal P=(V_1,\ldots,V_k)$ satisfying
$M(\mathcal P)\le f_k(m)$ and
\begin{equation}
 \binom{k+1}{2}e(V_i)+\frac{k}{2}\sum_{j\ne i}e(V_j)\le m
 \qquad(1\le i\le k).
 \label{eq:weighted}
\end{equation}
\end{theorem}

\begin{corollary}\label{cor:coefficient}
For every $k\ge2$, the largest coefficient $c(k)$ for which
\eqref{eq:problem} holds for every graph is $k/2$.
\end{corollary}

The connection between the two theorems is the identity
$kf_k(m)+g_k(m)=2m/k$.
Set $\ph_k(\mathcal P)=kM(\mathcal P)+S(\mathcal P)$.
The maximum of the left sides of \eqref{eq:weighted} is
$(k/2)\ph_k(\mathcal P)$, so the weighted conclusion is equivalent to
\begin{equation}
 \ph_k(\mathcal P)\le 2m/k.
 \label{eq:target}
\end{equation}
In the active range, Theorem~\ref{thm:simultaneous} and integrality give
$\ph_k\le2m/k+\gamma_k-k\{f_k(m)\}$.
This proves Theorem~\ref{thm:weighted} directly for $2\le k\le6$,
and reduces the remaining argument to a narrow interval above each
integer threshold. A further deletion argument removes the residual
error. The partitions witnessing the two main theorems may differ:
we do not assert that one partition simultaneously attains both
\eqref{eq:simultaneous} and \eqref{eq:weighted}.

The common tools are proved in Section~\ref{sec:tools}.
For a graph with $w$ edges, the central lemma finds an independent set
whose vertex degrees are at most $h(w)$ and whose degree sum exceeds
$h(w)$, unless the nonisolated support is complete.
Section~\ref{sec:simultaneous} proves
Theorem~\ref{thm:simultaneous} by induction on $k$.
Deleting down to one edge above the integer capacity handles larger
excesses; a sum of boundary slacks and a two-vertex exchange close
the final case.
Section~\ref{sec:weighted} uses that theorem for rounding and then
proves the weighted result by deleting strictly below the threshold.
Both arguments retain one part and repartition its complement.
Their local repairs start from genuine maximum cuts; the final
partitions need not remain maximum cuts.
Section~\ref{sec:sharpness} proves sharpness and discusses the
relationship between the two conclusions.
The only external partition theorems used in the proofs are the
bottleneck and joint bipartition results of \cite{BS99}.

\section{Common partition tools}\label{sec:tools}

We first collect the analytic identities and structural lemmas used
in both inductions. If $h(m)=kt$, $\tau=T_t$, and $q=k-1$, then
\begin{equation}
 f_k(m)=\tau,\quad
 g_k(m)=\frac{kt^2-(k-2)t}{2},\quad
 k\tau+g_k(m)=\frac{2m}{k},\quad
 m-(2k-1)\tau=T_{qt-1}.
 \label{eq:identities}
\end{equation}
For $q\ge2$, the function $g_q$ is convex, $g_q(0)=0$, and
\begin{equation}
 g_q(T_z)=\frac{z(z-q+2)}{2q}\quad(z\ge0),\qquad
 g_q'(x)=\frac1q-\frac{q-1}{q(2h(x)+1)}\le\frac1q.
 \label{eq:g-calculus}
\end{equation}
Consequently $g_q(x)\le\max\{0,g_q(U)\}$ whenever $0\le x\le U$.
We use this endpoint estimate because $g_q$ need not be increasing
near zero.

The functions $b_k$ are nonnegative, nondecreasing, convex and
$1/k$-Lipschitz. In the active range, with
$z>\lfloor(k-1)/2\rfloor$ in the second identity,
\begin{equation}
 b_k'(x)=\frac1k-\frac{k-1}{k(2h(x)+1)},\qquad
 b_k(T_z)=\frac{z(z-k+2)}{2k}+\gamma_k.
 \label{eq:calculus}
\end{equation}
These assertions follow by differentiation and continuity at the
join, where the right derivative is nonnegative.
Also $\gamma_{k-1}\le\gamma_k$ for $k\ge3$, and
\begin{equation}
 b_k(m)\le g_k(m)+\beta_k
 =\frac{(h(m)-(k-2)/2)^2}{2k}.
 \label{eq:comparison}
\end{equation}
In the zero range the inequality follows from the square on the
right; in the active range it follows from $\gamma_k\le\beta_k$.

An $r$-critical subgraph has at least $r$ vertices and minimum degree
at least $r-1$. Hence $\chi(H)\le h(e(H))+1$ for every graph $H$.
Likewise, the minimum positive degree of a graph with $w>0$ edges
is at most $h(w)$: if that degree is $d$, there are at least $d+1$
nonisolated vertices and $2w\ge d(d+1)$.

The next argument records the parity correction in the classical
large-cut estimate; compare \cite{BScut02} and
\cite[Lemmas~2.2--2.3]{KW25}.

\begin{lemma}[A large cut]\label{lem:cut}
Every maximum $k$-cut of a graph with $m$ edges has
$S\le b_k(m)$.
\end{lemma}
\begin{proof}
A uniform random assignment of vertices to $k$ parts gives
$S\le m/k$ for every maximum cut. For the sharper bound,
put $N=\chi(G)$. If $N\le k$, a proper colouring gives $S=0$.
Otherwise $Q=\binom N2\le m$. Take a proper $N$-colouring and
randomly group its colour classes into $k$ groups of sizes differing
by at most one. Writing $N=k\ell+r$, $0\le r<k$, the number of pairs
of labels in one group is
\[
 J_{N,k}=k\binom\ell2+r\ell
 =\frac{N(N-k)+r(k-r)}{2k}
 \le b_k(Q),
\]
because $r(k-r)\le\lfloor k^2/4\rfloor$.
The expected internal edge count is $mJ_{N,k}/Q$.

In the active range, put $c=(k-2)/2$. Then
\[
 \frac{b_k(T_z)}{T_z}
 =\frac{(z-c)^2-\epsilon_k/4}{kz(z+1)}.
\]
Its derivative has the nonnegative numerator
$(z-c)((k-1)z+c)+\epsilon_k(2z+1)/4$ when $z\ge c$.
Since $h(m)\ge N-1\ge k$, it follows that
$b_k(Q)/Q\le b_k(m)/m$. Thus some grouping has at most $b_k(m)$
internal edges, and a maximum cut has no more.
\end{proof}

In particular, every maximum $k$-cut satisfies
\begin{equation}
 S\le g_k(m)+\beta_k.
 \label{eq:maxcut}
\end{equation}

\begin{lemma}[A strict weighted independent set]\label{lem:independent}
Let $H$ have $w>0$ edges, and put $u=h(w)$. There is an independent set
of positive-degree vertices, each of degree at most $u$, whose degree
sum is at least $u$. The degree sum can be made greater than $u$ unless
the nonisolated support of $H$ is $K_{u+1}$, with $u$ an integer.
\end{lemma}
\begin{proof}
Let $P=\{v:d_H(v)>u\}$, $p=|P|$, and $L=V(H)\setminus P$.
If $p=0$, select in a uniformly random ordering each positive-degree
vertex preceding all its neighbours. The selected set is independent and its expected
degree sum is
\[
 \sum_{v:d_H(v)>0}\frac{d_H(v)}{d_H(v)+1}
 \ge\frac{2w}{u+1}=u.
\]
The inequality is strict unless every positive degree equals $u$.
In that case there are exactly $u+1$ nonisolated vertices, which form
$K_{u+1}$.

Suppose $p>0$, and put $x=h(e(H[L]))$, so $e(H[L])=T_x$.
The degree sum on $P$ is
greater than $pu$, so $p<u+1$ and
\[
 0\le T_x<T_u+\binom p2-pu=T_{u-p}.
\]
Since $u-p>-1$, this implies $p<u$ and $x<u-p$.
Colour $H[L]$ properly with at most $x+1$ colours, using the full
$H$-degrees as vertex weights. Some colour class has weight at least
\[
 \frac{T_u-\binom p2+T_x}{x+1}>u,
\]
where strictness follows from
\[
 2\left(T_u-\binom p2+T_x-u(x+1)\right)
 =(u-x-p)(u-x+p-1)>0.
\]
Discard isolated vertices from the chosen class.
\end{proof}

The following lemma refines the one-edge counting argument in
\cite[Claim~3.9]{KW25}, recording both the parity correction and
the weighted consequence.

\begin{lemma}[The one-edge range]\label{lem:one}
If a graph with $m$ edges admits a $k$-partition with $M\le1$,
then it admits such a partition satisfying
$S\le b_k(m)$ and $\ph_k\le2m/k$.
If $f_k(m)<2$, this partition can also be chosen with $M\le f_k(m)$.
\end{lemma}
\begin{proof}
Choose a partition whose sorted internal edge vector is
lexicographically minimum among all $k$-partitions.
Its maximum is at most one. Let $y$ parts contain one edge and let
$z=k-y$ contain no edges. If $y=0$, all conclusions
are immediate, so assume $y>0$.

Two one-edge parts have at least four edges between them. Otherwise
their union has at most five edges, and the joint bipartition theorem
\cite[Theorem~1]{BS99} replaces them by two parts with maximum at most
one and total at most one, improving the sorted vector.
A one-edge part and a zero-edge part have at least two edges between
them, since a graph with at most two edges is bipartite.
Two zero-edge parts have at least one edge between them; otherwise
merge them and split a one-edge part into two independent sets.
Thus
\[
 m\ge y+4\binom y2+2yz+\binom z2=\binom{k+y}{2}.
\]
Since $y\ge1$, this implies
$\ph_k=k+y\le(k+y)(k+y-1)/k\le2m/k$.
Moreover, $h(m)\ge k$, and $g_k$ is increasing in this range.
Substitution at $m=\binom{k+y}{2}$ gives
\[
 S-g_k(m)\le\frac{(y-1)(k-y-1)}{2k}
 \le\frac{\lfloor(k-2)^2/4\rfloor}{2k}=\gamma_k.
\]
Hence $S\le b_k(m)$.
Finally, if $f_k(m)<2$, the bottleneck theorem
\cite[Theorem~3]{BS99} supplies the required initial partition.
If $f_k(m)<1$, its maximum is zero; the lexicographic minimum then
also has maximum zero. Thus $M\le f_k(m)$ in all cases.
\end{proof}

The next calculation extends the one-vertex boundary estimate used
in \cite[Lemma~4.3]{KW25} to arbitrary deletion sets.

\begin{lemma}[Deleting from a part]\label{lem:boundary}
Put $q=k-1$. Suppose $A\subseteq V(G)$ satisfies
$d_{V(G)\setminus A}(v)\ge qd_A(v)$ for every $v\in A$.
This property holds for every part of a maximum $k$-cut and remains
true when vertices are removed from $A$, with the ambient graph fixed.
For $R\subseteq A$, put $w=e(A)$, $z=e(R)$,
$a=e(A\setminus R)$ and $\delta=w-a$.
Then the graph on all vertices outside $A\setminus R$ has at most
\begin{equation}
 m-(2k-1)w+q\delta+kz
 =m-(2k-1)a-k(\delta-z)
 \label{eq:boundary}
\end{equation}
edges.
\end{lemma}
\begin{proof}
In a maximum cut, moving a vertex to any other part cannot decrease
$S$, so its degree into each other part is at least its internal degree.
Shrinking $A$ decreases retained internal degrees and increases
external degrees. The old internal degree sum on $A\setminus R$ is
$2w-\delta-z$, and the edges from $R$ to $A\setminus R$ number
$\delta-z$. Thus the new boundary has at least
$q(2w-\delta-z)+(\delta-z)$ edges. Subtract this and $a$ from $m$.
\end{proof}

\begin{lemma}[A tight boundary forces a clique]\label{lem:tight}
Choose a maximum $k$-cut whose sorted internal edge vector is
lexicographically minimum. Let $A$ be a part of maximum internal edge
count and $B$ another part. If $e(A,B)=2e(A)$, then the nonisolated support of $G[A]$ is a
clique.
\end{lemma}
\begin{proof}
Put $E=e(A)$ and $a=E-e(B)\ge0$.
Local optimality and the equality of the boundary give
$d_B(v)=d_A(v)$ for every $v\in A$.
For a positive-degree vertex $v\in A$, lexicographic minimality
implies $d_A(v)\ge a$: otherwise moving $v$ to $B$ preserves $S$
and makes both affected counts less than $E$.

Suppose positive-degree vertices $x,y\in A$ are nonadjacent.
For $w\in B$, put $\beta(w)=d_A(w)-d_B(w)\ge0$.
Then $\sum_{w\in B}\beta(w)=2a$.
If $w$ is adjacent to $x$ or $y$, exchanging that vertex with $w$
changes $S$ by $\beta(w)-2$; hence $\beta(w)\ge2$ there.
It follows that $|N_B(x)\cup N_B(y)|\le a$.
But both neighbourhoods have size at least $a$, and are nonempty.
They are consequently the same set of size $a>0$;
$d_A(x)=d_A(y)=a$, and every common neighbour has $\beta=2$.

Move $x$ to $B$, preserving $S$.
Since $x$ and $y$ are nonadjacent, $y$ still has equal internal and
$B$-degrees. Each common neighbour now has reverse slack zero,
as moving $x$ decreases its $A$-degree and increases its $B$-degree
by one. Exchanging $y$ with a common neighbour therefore decreases
$S$ by two, a contradiction.
\end{proof}

\section{Sharp simultaneous bounds}\label{sec:simultaneous}

We prove Theorem~\ref{thm:simultaneous} by induction on $k$.
For $k=2$, the joint bipartition theorem of
\cite[Theorem~1]{BS99} gives both bounds, since
$b_2(m)=h(m)^2/4$.
Fix $k\ge3$, put $q=k-1$, and assume the theorem for $q$.
Write $h(m)=kt$, $\tau=T_t$ and $C=\lfloor\tau\rfloor$.
Lemma~\ref{lem:one} handles $\tau<2$, so assume $\tau\ge2$;
in particular $t>3/2$.
Put $L=T_{qt-1}$. The following baseline will be used repeatedly:
\begin{equation}
 \tau+b_q(L)-b_k(m)
 =\frac{q-1}{2q}+\gamma_q-\gamma_k
 \le\frac{q-1}{2q}<\frac12.
 \label{eq:baseline}
\end{equation}
Every evaluation in this identity is in its active range.

We also record
\begin{equation}
 L-k>0,\qquad b_q(L)-b_q(L-k)>\frac{k}{2q}.
 \label{eq:drop}
\end{equation}
For $q\ge3$,
\[
 L-k-T_{q-3/2}>\frac{5q^2-6q-11}{8}>0.
\]
Thus the interval $[L-k,L]$ is active and $b_q'>1/(2q)$ there.
For $q=2$, $L>3$, and convexity makes the increment
$b_2(L)-b_2(L-3)$ at least $b_2(3)-b_2(0)=1>3/4$.
This proves \eqref{eq:drop} in every case.

Choose a maximum $k$-cut with lexicographically minimum sorted internal
counts. Its total is at most $b_k(m)$ by Lemma~\ref{lem:cut}.
Let $A$ be a part of maximum internal edge count, and put $E=e(A)$.
If $E\le C$, we are done.

\subsection{Excess of at least two edges}

Suppose $E\ge C+2$.
Repeatedly delete a vertex of minimum positive internal degree from
$A$, stopping when the count first becomes at most $C+1$.
Consider the set immediately before the last deletion; call it $A$
again, and put $w=e(A)=C+J$, $u=h(w)$ and $d=\lfloor u\rfloor$.
The degree of the proposed last vertex shows that
$2\le J\le d+1$.
All previous deletions remain outside $A$, and the aggregate local
condition in Lemma~\ref{lem:boundary} still holds.

Unless the nonisolated support of $G[A]$ is $K_{d+1}$, with $u=d$,
Lemma~\ref{lem:independent} provides an independent set of degree
sum at least $d+1\ge J$, all of whose degrees are at most $d$.
If a vertex has degree at least $J$, select it. Otherwise take a
shortest initial segment whose degree sum reaches $J$.
The selected independent set has degree sum $\delta$ with
\begin{equation}
 J\le\delta\le\max\{d,2J-2\}.
 \label{eq:selection}
\end{equation}
The same conclusion holds in the clique case when $J\le d$, by
selecting one clique vertex.

Put $r=w-\tau=J-\{\tau\}>1$ and $a=w-\delta\le C$.
Since $u-t=2r/(u+t+1)$ and $2J-2<2r$,
\eqref{eq:selection} gives $\delta<t+2r$.
For the remaining induced graph, Lemma~\ref{lem:boundary} gives
$m'\le U=m-(2k-1)w+q\delta$, and
\[
 U-T_{qt}=q(\delta-t)-(2q+1)r<-r<0.
\]
The induction hypothesis on this graph therefore produces $q$ parts
with largest count at most $T_{h(m')/q}\le\tau$.

For the total count, the same boundary estimate gives
\[
 m'+qa\le m-kw=L+q\tau-kr<L-k+q\tau.
\]
By monotonicity and the $1/q$-Lipschitz property of $b_q$,
\begin{align*}
 a+b_q(m')
 &\le a+b_q\bigl(L-k+q(\tau-a)\bigr)\\
 &\le\tau+b_q(L-k)<b_k(m),
\end{align*}
where \eqref{eq:baseline} and \eqref{eq:drop} give the last inequality.

The only exception is a clique support $K_{d+1}$ with $J=d+1$.
Then $C=T_{d-1}-1$, and $C\ge2$ implies $d\ge3$.
Delete two adjacent clique vertices, so
$\delta=2d-1$, $z=1$, and $a=T_{d-2}\le\tau-1$.
Writing $\theta=\{\tau\}$, the corrected boundary estimate is
\[
 m'\le U=L-(d-1)-(2q+1)(1-\theta)<L.
\]
Both the child capacity and its total bound now follow immediately:
$a+b_q(m')\le\tau-1+b_q(L)<b_k(m)$ by \eqref{eq:baseline}.

Thus if a desired partition has not already been constructed, the
largest part of the \emph{original} extremal cut has $E=C+1$.
All the local and lexicographic properties of that original cut are
available in the remainder of the proof.

\subsection{A repair for the last one-edge excess}

Assume $E=C+1=\tau+\eta$, where $0<\eta\le1$.
Relabel the parts so that $A=V_1$.
For $v\in A$ and an external part $V_j$, define
\[
 \alpha_j(v)=d_{V_j}(v)-d_A(v)\ge0,\qquad
 \xi(v)=\sum_{j=2}^k\alpha_j(v).
\]
For a nonempty independent set $I\subseteq A$ of positive-degree
vertices, put $c=\sum_{v\in I}d_A(v)$ and
$P=\sum_{v\in A\setminus I}\xi(v)$.

\begin{lemma}[Linear repair]\label{lem:repair}
Under the current induction hypothesis, a desired $k$-partition exists
if some such independent set satisfies
\begin{equation}
 c-\frac Pq\le t+\frac{2q+1}{q}\eta,
 \qquad \frac ct+\frac{P}{q-1}\ge1.
 \label{eq:repair}
\end{equation}
\end{lemma}
\begin{proof}
Retain $A\setminus I$, with $a=E-c\le C\le\tau$.
The exact retained slack gives the boundary estimate
\[
 m'\le X:=L+qc-(2q+1)\eta-P.
\]
In particular $X\ge0$, and the first condition in \eqref{eq:repair}
is precisely $X\le T_{qt}$. Induction on the complement therefore
respects the capacity $\tau$. It remains to show
$a+b_q(X)\le b_k(m)$.

Put $L_-=T_{qt-2}$.
If $X\le L_-$, then $a\le\tau$ and
\[
 b_q(L)-b_q(L_-)=t-\frac12-\frac1{2q}>\frac34,
\]
which is more than the baseline in \eqref{eq:baseline}.
If $L_-\le X\le L$, then $b_q'>1/(2q)$ on this interval, and
\begin{align*}
 a+b_q(X)-b_k(m)
 &\le\frac{q-1}{2q}+\eta-c-\frac{L-X}{2q}\\
 &=\frac{q-1}{2q}-\frac c2-\frac{\eta+P}{2q}<0,
\end{align*}
since $c\ge1$.

Finally, suppose $L\le X\le T_{qt}$ and write
$h(X)=qt-1+\sigma$, where $0\le\sigma\le1$.
Since
\[
 X-L=qt\,\sigma+\frac{\sigma^2-\sigma}{2}\le qt\,\sigma,
\]
we have $\sigma\ge[qc-(2q+1)\eta-P]/(qt)$.
Using \eqref{eq:calculus} and \eqref{eq:baseline}, cancellation gives
\begin{align*}
 a+b_q(X)-b_k(m)
 &\le\frac{q-1}{2q}-\frac{k\eta}{q}
       -\frac{q-1}{2q}\sigma-\frac Pq\\
 &\le\frac{q-1}{2q}-\frac{q-1}{2q}\frac ct-\frac{P}{2q}
 \le0.
\end{align*}
For the second inequality, substitute the lower bound on $\sigma$:
the coefficient of $\eta$ is nonpositive and the coefficient of $P$
is at most $-1/(2q)$, because $t>1$.
The last inequality is the second condition in \eqref{eq:repair}.
All arguments $L_-$ and above are in the active range; monotonicity
already handles smaller $X$ in the first case.
\end{proof}

\subsection{The final slack sum}

Suppose no independent set gives the repair.
Put $K=h(E)>t$ and $U=t+(2q+1)\eta/q$.
Since $K-t=2\eta/(K+t+1)$, we have $K<U$.
Lemma~\ref{lem:independent} supplies an independent set of positive
degrees at most $K$ and total degree at least $K>t$.
Choose an inclusion-minimal subset
$I=\{v_1,\ldots,v_r\}$ whose degree sum $c$ is at least $t$.
Put $d_i=d_A(v_i)$, so $c-d_i<t$ for each $i$.
If $r=1$, both conditions in \eqref{eq:repair} hold, since $c\le K<U$.
Thus $r\ge2$.

Let $P_0=\sum_{v\in A\setminus I}\xi(v)$ and
$s=\sum_{i=1}^r\xi(v_i)$.
The set $I$ satisfies the total condition in \eqref{eq:repair}; its
capacity failure implies $c-P_0/q>U>t$, and hence $c>t$.
Each nonempty set $I\setminus\{v_i\}$ satisfies capacity automatically,
because $c-d_i<t$. Its total condition must fail:
\[
 \frac{c-d_i}{t}+\frac{P_0+\xi(v_i)}{q-1}<1.
\]
Summing over $i$ gives
\begin{equation}
 rP_0+s<(q-1)\left(r-(r-1)\frac ct\right)<q-1.
 \label{eq:slack-sum}
\end{equation}
For each of the $q$ external parts, the number
$e(A,V_j)-2E=\sum_{v\in A}\alpha_j(v)$ is a nonnegative integer.
Their sum is $P_0+s\le rP_0+s<q$.
One of them is therefore zero.
Lemma~\ref{lem:tight} forces the nonisolated support of $G[A]$ to be
a clique, contradicting the independent positive-degree set $I$ of
size at least two. This proves that a repair exists, and completes
the induction and the proof of Theorem~\ref{thm:simultaneous}.

\section{The sharp weighted inequality}\label{sec:weighted}

We now use Theorem~\ref{thm:simultaneous} to prove
Theorem~\ref{thm:weighted}. Rounding settles the small values of $k$
and all but a short interval of fractional thresholds. To close the
remaining induction, we keep a weaker total-edge bound for the same
partition.

\begin{proposition}\label{prop:weighted}
For every integer $k\ge2$ and every graph with $m$ edges, there is a
$k$-partition $\mathcal P$ satisfying
\begin{equation}
 M(\mathcal P)\le f_k(m),\qquad
 \ph_k(\mathcal P)\le\frac{2m}{k},\qquad
 S(\mathcal P)\le g_k(m)+\frac{5k}{8}.
 \label{eq:main-joint}
\end{equation}
\end{proposition}

The first two inequalities imply Theorem~\ref{thm:weighted}.
The last inequality is an auxiliary condition for the induction,
not a loss in the weighted conclusion.

\subsection{Rounding and supplementary estimates}

\begin{lemma}[Rounding the sharp simultaneous bounds]\label{lem:rounding}
Suppose $h(m)>\lfloor(k-1)/2\rfloor$, and put
$\theta=\{f_k(m)\}$ and $A=2m/k$.
The partition supplied by Theorem~\ref{thm:simultaneous} satisfies
$\ph_k\le A$ whenever
\begin{equation}
 \gamma_k-k\theta<1-\{A\}.
 \label{eq:rounding}
\end{equation}
In particular, this holds if $\theta\ge\gamma_k/k$.
For every $2\le k\le6$, Theorem~\ref{thm:simultaneous} supplies a partition
satisfying all three conclusions of Proposition~\ref{prop:weighted}.
\end{lemma}
\begin{proof}
Since $M$ is an integer and $kf_k(m)+g_k(m)=A$, we have
\begin{equation}
 \ph_k\le A+\gamma_k-k\theta.
 \label{eq:rounded-bound}
\end{equation}
The integer $\ph_k$ is at most $A$ if the right side is less than
$\lfloor A\rfloor+1$, which is precisely \eqref{eq:rounding}.

We next note that $f_k(m)\in\mathbb Z$ implies $A\in\mathbb Z$.
Indeed, put $t=h(m)/k$ and $n=f_k(m)=T_t$.
The identity $m=k^2n-k(k-1)t/2$ makes $t$ rational.
It is a root of the monic polynomial $X^2+X-2n$, so $t$ is an integer;
hence $A=t(kt+1)$ is an integer.

For $2\le k\le6$, the respective constants $\gamma_k$ are
$0,0,1/8,1/5,1/3$. Each is less than $1$ and at most
$\gcd(2,k)/k$, the spacing of the lattice containing $A$.
If $\theta>0$, then
$\gamma_k-k\theta<\gcd(2,k)/k\le1-\{A\}$.
If $\theta=0$, then $A$ is an integer and $\gamma_k<1$ suffices.
If $h(m)\le\lfloor(k-1)/2\rfloor$, use the zero-internal-edge partition instead.
Finally $S\le g_k(m)+\beta_k<g_k(m)+5k/8$ in every case, so the
auxiliary assertion also holds.
\end{proof}

\begin{lemma}[A triangular maximum in a maximum cut]\label{lem:triangle}
Let $k\ge2$. If a maximum $k$-cut has largest internal edge count
$M=T_d\le f_k(m)$ for an integer $d\ge0$, then it satisfies
$\ph_k\le2m/k$.
\end{lemma}
\begin{proof}
The case $d=0$ is immediate. If $m\ge k^2T_d$, use $S\le m/k$.
Otherwise put $N=\lfloor h(m)\rfloor+1$.
The graph has a proper $N$-colouring, with unused colour labels added if
necessary. Randomly partition these labels into $k$ groups whose sizes
differ by at most one. If $J_{N,k}$ is the internal edge sum of such a
partition of $K_N$, the expected internal edge sum of $G$ is
$m\,J_{N,k}/\binom N2$. The maximum cut therefore has
\[
 S\le m\,\frac{J_{N,k}}{\binom N2}.
\]
The inequality $T_d\le f_k(m)=T_{h(m)/k}$ gives $h(m)\ge kd$,
whereas $m<k^2T_d<T_{k(d+1)}$ gives $h(m)<k(d+1)$.
Thus $kd+1\le N\le k(d+1)$.
Writing $N=kd+r$ with $1\le r\le k$, we have
$J_{N,k}=k\binom d2+rd$, and consequently
\[
 kT_d+J_{N,k}=dN\le\frac{N(N-1)}{k}.
\]
Since $m\ge\binom N2$, it follows that
\[
 kT_d+S
 \le kT_d+
 m\left(\frac2k-\frac{kT_d}{\binom N2}\right)
 \le\frac{2m}{k}.
\]
\end{proof}

\begin{lemma}[A degree estimate]\label{lem:degree}
Let $k\ge3$, $q=k-1$, and $C=3+2/q$.
Let $w$ be a positive nontriangular integer and suppose
$0\le\varepsilon<\beta_k/k$.
Set $t=h(w+\varepsilon)$.
Every graph with $w$ edges has a positive-degree vertex of degree
$\delta\le t-C\varepsilon$.
\end{lemma}
\begin{proof}
Let $s$ be the minimum positive degree and put $v=C\varepsilon$.
Since $C\le4$, we have $2\varepsilon\ge v/2$; moreover
\[
 0\le v<\frac{(3q+2)(q-1)^2}{8q(q+1)^2}<\frac38.
\]
The nonisolated support has at least $s+2$ vertices: if it had
$s+1$, it would be $K_{s+1}$ and $w$ would be triangular.
Thus $2w\ge s(s+2)$. For $s\ge2$,
\begin{align*}
 2(w+\varepsilon)-(s+v)(s+v+1)
 &\ge s-(2s+1/2)v-v^2\\
 &>s/4-21/64\ge11/64>0.
\end{align*}
Hence $t>s+v$. If $s=1$, the nontriangular positive integer $w$
is at least $2$, so $t\ge h(2)>3/2>1+v$ as well.
A vertex of degree $s<t-C\varepsilon$ proves the assertion.
\end{proof}

\begin{lemma}[Two convexity estimates]\label{lem:convex}
Let $k\ge3$, $q=k-1$, $h(m)=kt$, $\tau=T_t$, and $t\ge3/2$.
Put $R=m-k\tau=kqt^2/2$.
Then
\begin{equation}
 a+g_q(x)\le g_k(m)+\frac{q-1}{2q}
 \quad\text{if }0\le a\le\tau,\quad 0\le x\le R-qa.
 \label{eq:trapezoid}
\end{equation}
Moreover, suppose a retained part has $0\le a\le\tau-1$ internal edges and
the subgraph on all other vertices has $m'$ edges with
$m'\le m-(2k-1)a-k$.
If a $q$-partition of that subgraph has largest internal count $b\le a$
and total internal count $S'\le g_q(m')+5q/8$, then
\begin{equation}
 (k+1)a+S'<\frac{2m}{k}.
 \label{eq:low}
\end{equation}
\end{lemma}
\begin{proof}
The function $a+g_q(x)$ is convex on the trapezoid in
\eqref{eq:trapezoid}. Its four vertices are
$(0,0)$, $(\tau,0)$, $(0,R)$, and $(\tau,T_{qt-1})$.
At the first two, the value is at most $\tau\le g_k(m)$.
Since $h(R)\ge qt$, the third also has value at most $g_k(m)$.
At the last vertex, the value is exactly
$g_k(m)+(q-1)/(2q)$. This proves \eqref{eq:trapezoid}.

For the second assertion put $W(a)=m-(2k-1)a-k$.
We have $W(a)\ge W(\tau-1)=T_{qt-1}+q$.
In particular, $g_q(W(a))\ge0$ by \eqref{eq:g-calculus}, and convexity
gives $g_q(m')\le g_q(W(a))$.
The derivative of $(k+1)a+g_q(W(a))$ is at least
$k+1-(2k-1)/q=q-1/q>0$.
Evaluate at $a=\tau-1$, and use
$h(T_{qt-1}+q)\ge qt-1$. Direct substitution yields
\begin{align*}
 q\left((k+1)a+S'-\frac{2m}{k}\right)
 &\le \frac{q-1}{2}-kq+\frac{5q^2}{8}\\
 &=-\frac{3q^2}{8}-\frac q2-\frac12<0.
\end{align*}
\end{proof}

\subsection{The induction}

We now prove Proposition~\ref{prop:weighted} by induction on $k$.
The cases $2\le k\le6$ follow from Lemma~\ref{lem:rounding}.
Fix $k\ge7$, put $q=k-1$, and write
$h(m)=kt$, $\tau=T_t$, $n=\lfloor\tau\rfloor$, and
$\theta=\tau-n$.

If $\tau<2$, Lemma~\ref{lem:one} proves all three assertions.
If $\theta\ge\gamma_k/k$, use Theorem~\ref{thm:simultaneous} and Lemma~\ref{lem:rounding}.
Here $\tau\ge2$ ensures $h(m)>\lfloor(k-1)/2\rfloor$, so the active formula applies.
Its partition satisfies all three required bounds.
We may therefore assume
\begin{equation}
 \tau\ge2,\qquad t>3/2,\qquad
 0\le\theta<\frac{\gamma_k}{k}<\frac18.
 \label{eq:remaining}
\end{equation}

Start with a maximum $k$-cut. If its largest count is at most $\tau$
and it already satisfies \eqref{eq:target}, its auxiliary bound follows
from \eqref{eq:maxcut}, and we are done.
There are two remaining cases.

\subsubsection*{Initial maximum at most $\tau$}

Let its largest count be $w\le\tau$, and suppose it violates
\eqref{eq:target}. Set $\varepsilon=\tau-w$.
Equations \eqref{eq:identities} and \eqref{eq:maxcut} imply
$0\le\varepsilon<\beta_k/k$.
By Lemma~\ref{lem:triangle}, $w$ is nontriangular.
Lemma~\ref{lem:degree} provides a vertex in the chosen largest part with
positive internal degree
\begin{equation}
 \delta\le t-\left(3+\frac2q\right)\varepsilon.
 \label{eq:repair-degree}
\end{equation}
Delete that vertex from the part and put $a=w-\delta$.
Then $a\le\tau-1$.
Let $m'$ be the number of edges in the subgraph induced by all vertices outside the retained
part, and put
$U=m-(2k-1)w+q\delta$.
By \eqref{eq:boundary}, $m'\le U$; moreover
\[
 U-T_{qt}
 =(2q+1)\varepsilon+q(\delta-t)
 \le-(q+1)\varepsilon\le0.
\]
Apply the complete induction hypothesis to this remaining induced subgraph.
If its largest internal count is $b$ and its total internal count is
$S'$, then
\begin{equation}
 b\le f_q(m')\le\tau,\qquad
 qb+S'\le\frac{2m'}q,\qquad
 S'\le g_q(m')+\frac{5q}{8}.
 \label{eq:complement}
\end{equation}

If $b\ge a$, the new $k$-partition satisfies
\begin{align*}
 \ph_k
 &\le a+b+\frac{2m'}q\\
 &\le \tau+\frac{2m}{q}
       -\left(3+\frac2q\right)w+\delta.
\end{align*}
Subtracting $2m/k$ and using \eqref{eq:identities}, its excess is at most
$(3+2/q)\varepsilon+\delta-t\le0$.
If $a\ge b$, Lemma~\ref{lem:convex} applies, since
$m'\le m-(2k-1)a-k\delta\le m-(2k-1)a-k$.
This proves the exact target in both subcases.

We must preserve the auxiliary bound for the same partition.
Convexity gives
\[
 a+S'\le\frac{5q}{8}+
 \max\{a,\ a+g_q(U)\}.
\]
Here $a\le\tau\le g_k(m)$, $\varepsilon<\beta_k/k<1/8$, and
$U=T_{qt-1}+(2q+1)\varepsilon+q\delta
 \ge T_{qt-1}+q$.
Cancellation of the linear $\delta$ terms yields
\begin{align*}
 a+g_q(U)
 &=\frac mq-\frac{kw}{q}-\frac{q-1}{2q}h(U)\\
 &\le g_k(m)+\frac{q-1}{2q}+\frac{k\varepsilon}{q}\\
 &<g_k(m)+\frac{5q-3}{8q}
 <g_k(m)+\frac58.
\end{align*}
This completes all three assertions in this case.

\subsubsection*{Initial maximum greater than $\tau$}

Choose a part $A$ of maximum internal edge count in the maximum cut.
Repeatedly delete a vertex of minimum positive internal degree, without
repartitioning the other vertices, until the retained count first becomes
at most $\tau$.
At the last step, let the old induced graph be $H=G[A]$, let $w=e(H)>\tau$,
and put $u=h(w)$.
If the last deleted degree is $\delta_0$, then
$1\le\delta_0\le\lfloor u\rfloor$.
Since the resulting count is an integer at most $n$, the integer
$J=w-n$ satisfies $1\le J\le\delta_0\le\lfloor u\rfloor$.
We replace this last deletion by a suitable set deletion in the same old
set $A$. The local inequality in Lemma~\ref{lem:boundary} still holds for $A$.

Lemma~\ref{lem:independent} gives an independent set of vertices of degree
at most $u$ and total degree greater than $u$, except when $H$ is a
complete graph together with isolated vertices.
Thus, unless $H$ has nonisolated support $K_{d+1}$ and $u=J=d$, it has such
an independent set of total degree at least $J+1$.
For the complete graph with $J<d$, a single clique vertex already has
degree at least $J+1$.
In every nonexceptional case, take a shortest initial segment whose
degree sum reaches $J+1$.
Its degree sum $\delta$ satisfies
\begin{equation}
 J+1\le\delta\le J+\lfloor u\rfloor\le J+u.
 \label{eq:overshoot}
\end{equation}
Indeed, the sum before the last chosen vertex is an integer at most $J$,
and the final vertex has degree at most $\lfloor u\rfloor$.
Since the set is independent, $a=w-\delta\le n-1\le\tau-1$.

Put $r=w-\tau=J-\theta$.
Then $r>7/8$, and
$u-t=2r/(u+t+1)<r/2$.
It follows from \eqref{eq:overshoot} that
\[
 \delta-t\le r+\theta+(u-t)
 <\frac32r+\theta<2r,
\]
where $\theta<r/2$ follows from $\theta<1/8$ and $r>7/8$.
For $U=m-(2k-1)w+q\delta$, we consequently have
\[
 U-T_{qt}=q(\delta-t)-(2q+1)r<-r<0.
\]
Apply induction to the remaining induced subgraph, obtaining \eqref{eq:complement}.
If $b\ge a$, the same calculation as above gives
\[
 \ph_k-\frac{2m}{k}
 \le \delta-t-\left(3+\frac2q\right)r
 <-\left(1+\frac2q\right)r<0.
\]
If $a\ge b$, apply \eqref{eq:low}, since $a\le\tau-1$ and $\delta\ge1$.

For the auxiliary bound, \eqref{eq:boundary} gives directly
\[
 m'+qa\le m-kw<m-k\tau=R.
\]
Thus \eqref{eq:trapezoid} applies to the actual pair $(a,m')$, and
\[
 a+S'\le
 g_k(m)+\frac{q-1}{2q}+\frac{5q}{8}
 <g_k(m)+\frac{5k}{8}.
\]
Notice that this argument does not require $\delta\le u$:
the weaker upper bound in \eqref{eq:overshoot} is precisely what permits
the strict passage below the integer threshold.

\subsubsection*{The exceptional complete internal graph}

It remains to treat the exception just identified:
the nonisolated support of $H$ is $K_{d+1}$, $w=T_d$, and $J=d$.
Thus $n=T_{d-1}$ and $\tau=T_{d-1}+\theta$.
Since $n\ge2$, we have $d\ge3$, and $t\ge d-1$.
Delete two adjacent clique vertices.
For this deletion, $\delta=2d-1$, $z=1$, and
$a=T_{d-2}\le\tau-1$.
The correction for the edge inside the deleted set is retained in
Lemma~\ref{lem:boundary}; it gives
\begin{align}
 m'&\le U:=m-(2k-1)w+q(2d-1)+k \notag\\
   &=m-(2k-1)a-2k(d-1) \notag\\
   &=T_{qt-1}-(d-1)+(2q+1)\theta.
 \label{eq:clique-U}
\end{align}
The actual edge count is nonnegative, so $U\ge0$.
Also, using only $\theta<1$ and $t\ge d-1$,
\[
 U-T_{qt}
 =-qt-(d-1)+(2q+1)\theta
 <k(3-d)-1\le-1.
\]
The partition of the remaining induced subgraph therefore again satisfies
\eqref{eq:complement}.

If $b\ge a$, the estimate including the correction $kz$ gives
\begin{align*}
 \ph_k-\frac{2m}{k}
 &\le 2d-1-t
       -\left(3+\frac2q\right)(d-\theta)+\frac{2k}{q}\\
 &<5-2d+\frac{2(2-d)}q<0.
\end{align*}
If $a\ge b$, use \eqref{eq:low} and the second expression in
\eqref{eq:clique-U}, since $2(d-1)\ge1$.

Finally, $w-1-\tau=d-1-\theta>0$, and \eqref{eq:boundary} gives
$m'+qa\le m-k(w-1)<m-k\tau$.
The same trapezoid estimate \eqref{eq:trapezoid} therefore applies:
\[
 a+S'\le g_k(m)+\frac{q-1}{2q}+\frac{5q}{8}
 <g_k(m)+\frac{5k}{8}.
\]
Thus the auxiliary bound is preserved in the exceptional case as well.

Every case gives the simultaneous conclusions
\eqref{eq:main-joint}, completing the induction and the proof of
Proposition~\ref{prop:weighted}, and hence of
Theorem~\ref{thm:weighted}.

\section{Sharpness and concluding remarks}\label{sec:sharpness}

\subsection{Complete graphs and the constants}

For $G=K_{k\ell+1}$, every $k$-partition has a part containing at
least $\ell+1$ vertices, and hence at least
$T_\ell=f_k(m)$ internal edges. This proves sharpness of the
bottleneck bound in both main theorems. A balanced partition has
\[
 M=T_\ell,\qquad
 S=k\binom{\ell}{2}+\ell=g_k(m),\qquad
 \ph_k=\ell(k\ell+1)=\frac{2m}{k}.
\]
Thus the weighted bound is also attained.

For the total internal count, a maximum $k$-cut of $K_N$ has
balanced part sizes: moving a vertex from a part of size $a$ to one
of size $b\le a-2$ strictly decreases $S$.
Write $N=k\ell+r$, $0\le r<k$, and put $Q=\binom N2$.
Its minimum total is $J_{N,k}=k\binom{\ell}{2}+r\ell$, with
\[
 J_{N,k}-g_k(Q)=\frac{r(k-r)-(k-1)}{2k}.
\]
When $k$ is even, this equals $\gamma_k$ for $r=k/2$.
When $k$ is odd, it equals $\gamma_k$ for
$r=(k-1)/2$ or $(k+1)/2$.
Taking arbitrarily large $\ell$ proves that neither parity constant
in the active branch of $b_k$ can be decreased.

\begin{proof}[Proof of Corollary~\ref{cor:coefficient}]
Theorem~\ref{thm:weighted} proves that $c(k)\ge k/2$.
For the reverse inequality, consider $K_{2k+1}$, which has
$m=k(2k+1)$ edges, and suppose that $c>k/2$.
If a part has at least four vertices, its own term in
\eqref{eq:problem} is at least $6\binom{k+1}{2}>m$.
Otherwise all parts have at most three vertices, and some part has
exactly three. Balancing part sizes gives $S\ge k+2$.
For a three-vertex part, the left side of \eqref{eq:problem}
is therefore at least
\[
 3\binom{k+1}{2}+c(k-1)
 >3\binom{k+1}{2}+\frac{k(k-1)}2
 =k(2k+1)=m.
\]
Thus no $c>k/2$ works for every graph.
\end{proof}

\subsection{The common mechanism and the remaining distinction}

The two theorems arise from the same boundary accounting.
Lemma~\ref{lem:boundary} converts a controlled deletion from one
part of a maximum cut into an edge bound on the graph to be
repartitioned. Lemma~\ref{lem:independent} supplies the needed
deletion and identifies its only equality obstruction, a complete
nonisolated support.
The two inductions use this information at different integer
thresholds. For the simultaneous theorem, stopping at
$\lfloor f_k(m)\rfloor+1$ provides enough saving whenever the excess
is at least two edges. The final one-edge excess is resolved by
Lemma~\ref{lem:repair} and the integer slack sum
\eqref{eq:slack-sum}.
For the weighted theorem, the sharp simultaneous bound first
restricts the fractional part of $f_k(m)$ to less than
$\gamma_k/k<1/8$.
The subsequent independent deletion passes strictly below
$\lfloor f_k(m)\rfloor$; the exceptional complete subgraph is
handled by deleting two adjacent vertices and retaining the
correction for their common edge.

This distinction also explains why the weighted result is more
than an immediate substitution into the simultaneous bound.
Such a substitution leaves an error of at most $\gamma_k$ in
$\ph_k$ before rounding. The additional argument removes that
error while preserving the sharp bottleneck capacity.
The auxiliary total-edge estimate in
Proposition~\ref{prop:weighted} closes the induction for the same
partition, but does not replace the sharp estimate of
Theorem~\ref{thm:simultaneous}.
Whether the three inequalities
$M\le f_k(m)$, $S\le b_k(m)$ and $\ph_k\le2m/k$ can always be
achieved by one partition is a further question not settled by
the present proofs.

\end{document}